\documentclass[12pt]{article}
\usepackage[margin=1in]{geometry}
\usepackage{amsmath,amssymb}

\usepackage[hidelinks]{hyperref}
\allowdisplaybreaks[2]
\usepackage{amsthm}
\title{Uniform local Sobolev bounds for the cubic Schr\"odinger equation in $\mathbb R^3$}
\author{%
  Haoran Wu\thanks{Department of Mathematics,  University of Notre Dame.
    Email: \href{mailto:hwu26@nd.edu}{\nolinkurl{hwu26@nd.edu}}.}%
}
\date{}

\begin{document}
\maketitle

\begin{abstract}
We consider the cubic nonlinear Schr\"odinger equation on $\mathbb R^3$
with a real, time-independent coefficient $\lambda(x)$. For $s>1$, assume
that $\lambda$ and $(1-\Delta)^{s/2}\lambda$ belong to
$L^n(\mathbb R^3)$ for some $3\le n<\infty$.
We prove that every global solution with initial data in $H^s(\mathbb R^3)$
and a uniform $H^1$ bound satisfies
$\sup_{t\in\mathbb R}\|u(t)\|_{H^s_{\mathrm{loc}}}<\infty$. This extends Bourgain's uniform local Sobolev estimate to coefficients of finite regularity satisfying the stated integrability assumptions.
\end{abstract}

\section{Introduction}

We consider the Cauchy problem
\[
 i\partial_t u+\Delta u+\lambda(x)|u|^2u=0,
 \qquad u(0)=\varphi\in H^s(\mathbb R^3),\qquad s>1,
\]
where $\lambda$ is real and independent of time. Suppose that $u$ exists
globally and that $\sup_{t\in\mathbb R}\|u(t)\|_{H^1}<\infty$.
Following Bourgain, we write $\|f\|_{H^s_{\mathrm{loc}}}=\sup_I\|f\|_{H^s(I)}$,
where $I$ ranges over all unit cubes in $\mathbb R^3$.
We ask whether this bound persists at the level of the uniform local $H^s$ norm. Bourgain established this estimate for constant coefficients and for smooth bounded coefficients~\cite[Proposition~1]{B}. In our notation, the estimate reads
$$\sup_{t\in\mathbb R}\|u(t)\|_{H^s_{\mathrm{loc}}}<\infty.$$
Our main result, Proposition~2, establishes the same estimate
under the assumption that
\[
    \lambda\in L^n(\mathbb R^3),
    \qquad D_x^s\lambda\in L^n(\mathbb R^3)
    \quad\text{for some }3\le n<\infty,
\]
where $D_x=(1-\Delta)^{1/2}$. Since $s>1\ge 3/n$, Sobolev
embedding for Bessel potential spaces~\cite[Chapter~V]{Stein1970}
gives $\lambda\in L^\infty(\mathbb R^3)$. We first prove the
case $n=10$ in Proposition~1. In this case, the fractional
Leibniz estimate~\cite{GO} pairs $D_x^s\lambda\in L^{10}$
with $u\in L^{5/2}$. Proposition~2 extends the argument to
the full range $3\le n<\infty$. We use dispersive decay away from the observation time. For the contribution near the observation time with bounded frequency indices, the local smoothing estimate gives a gain of half a derivative~\cite{ConstantinSaut1988,KPV1991}. Interpolation with the uniform $H^1$ bound then closes the argument.

\section{Uniform local Sobolev bounds}

\textbf{Proposition 1.} Let $s>1$ and set $D_x=(1-\Delta)^{1/2}$. Let $\lambda=\lambda(x)$ be real-valued and time-independent. Assume that
$$\lambda\in L^{10}(\mathbb R^3),\qquad D_x^s\lambda\in L^{10}(\mathbb R^3).$$
Suppose $u$ is a global energy-space solution of
$$i\partial_tu+\Delta u+\lambda(x)|u|^2u=0,\qquad u(0)=\varphi\in H^s(\mathbb R^3),
 \qquad \sup_{t\in\mathbb R}\|u(t)\|_{H^1}<\infty.$$
Then $\sup_{t\in\mathbb R}\|u(t)\|_{H^s_{\mathrm{loc}}}<\infty$.

\textbf{Proof.} Write $H^s_{\mathrm loc}$ for the supremum of the restriction norms over unit cubes. In sums over $I$ we use a disjoint unit-cube tiling. Let $u_1,u_2,u_3$ denote the three factors of $|u|^2u$, one of which is complex conjugated. For $t\ge0$ the integral equation is
\[
 u(t)=e^{it\Delta}\varphi+i\int_0^t e^{i(t-\tau)\Delta}[\lambda(x)|u|^2u](\tau)\,d\tau .
\]
Since the free evolution is unitary on $H^s$ and $\|\cdot\|_{H^s_{\mathrm loc}}\le\|\cdot\|_{H^s}$, it suffices to estimate
\begin{equation}
   \left\|\int_0^t e^{i(t-\tau)\Delta}
 [\lambda(x)|u|^2u](\tau)\,d\tau\right\|_{H^s_{\mathrm loc}}.
\end{equation}
We decompose the three inputs $u$, $\bar u$ and $\lambda u$ as follows. We use a smooth inhomogeneous Littlewood--Paley decomposition
as in~\cite[Chapter~2]{BCD2011}, with the zeroth block supported
in a ball and the $j$th block supported in
$2^{j-1}\leq |\xi|\leq 2^{j+1}$ for $j\geq 1$. In the following sum the factors $f,g,h$ are these three inputs in the positions of the middle, lowest, and highest frequencies, respectively. Sum over the six assignments, assigning tied indices to just one assignment by a fixed priority rule. With this convention, we obtain the identity
\begin{equation}
     D_x^s[\lambda |u|^2u]
 =\sum_{\mathrm assignments}\ \sum_{j_1\ge j_2\ge0}
 D_x^s\!\left[f^{(j_1)}g^{(j_2)}
       \sum_{k\ge j_1}^{*} h^{(k)}\right].
\end{equation}

The star enforces the tie rule (and omits an entire pair if its lower two indices are tied in the wrong order). Fix $j_1,j_2$ before estimating the sum over $k$. The passage to a model with a derivative on $h$, including its multiplier remainder, follows from the commutator estimate in~\cite[Theorem~1.9]{Li2019}. In \eqref{eq:firstpart}--\eqref{eq: secondbound} we compute bounds for the model with $f=u_1$, $g=u_2$, $h=\lambda u_3$. The same estimates also hold with a smooth high-pass or a single block on $D_x^sh$, since such an operator acts by convolution and is uniformly bounded with respect to the local norm. If $\lambda u$ occupies either of the two lower-frequency positions,
the same bounds apply. Indeed, $\lambda\in L^\infty$ and
$\nabla\lambda\in L^{10}$. By the product rule and
$H^1\hookrightarrow L^{5/2}$, multiplication by $\lambda$ is
bounded on $H^1$, and hence on $H^{-1}$ by duality.
Since $\lambda$ is independent of time, this also gives
$\|\partial_t(\lambda u)\|_{H^{-1}}\lesssim\|\partial_tu\|_{H^{-1}}$.
Moreover, on every unit time interval $J$, the product rule gives
\[
\|\lambda u\|_{L_t^{10/3}(J;W_x^{1,10/3})}
\leq
\|\lambda\|_\infty\|u\|_{L_t^{10/3}(J;W_x^{1,10/3})}
+\|\nabla\lambda\|_{10}\sup_{t\in J}\|u(t)\|_5.
\]
The first term is controlled by the unit-interval Strichartz estimate
for $u$, and the second by the uniform $H^1$ bound. We split this contribution into the two pieces
\begin{equation}
    \left\|\int_0^{t-\epsilon}e^{i(t-\tau)\Delta}
 [u_1^{(j_1)}u_2^{(j_2)}D_x^s(\lambda u_3)](\tau)\,d\tau\right\|_\infty \label{eq:firstpart}
\end{equation}
and
\begin{equation}
     \left\|\int_{t-\epsilon}^t e^{i(t-\tau)\Delta}
 [u_1^{(j_1)}u_2^{(j_2)}D_x^s(\lambda u_3)](\tau)\,d\tau\right\|_2. \label{eq:secondpart}
\end{equation}
Recall that $\lambda\in L^\infty$. Since each unit cube has volume one, the far-time $L^\infty$ norm and the near-time $L^2$ norm both control the output in $L^2(I)$. The parameter $0<\epsilon\le1$ will be chosen below. For the far-time contribution, we use the free Schrödinger dispersive estimate~\cite[Chapter~2]{Tao2006},
$$
  \|e^{i(t-\tau)\Delta}F\|_{L^\infty(\mathbb R^3)}
  \lesssim |t-\tau|^{-3/2}\|F\|_{L^1(\mathbb R^3)}.$$
\par\medskip
\textbf{Estimate for \eqref{eq:firstpart}.}

$$\begin{gathered}\eqref{eq:firstpart}\leq\int_0^{t-\epsilon}\left\|e^{i(t-\tau)\Delta}D_x^s\left[\lambda(x)u_1^{(j_1)}u_2^{(j_2)}(u_3)\right](\tau)\right\|_\infty d\tau\\\leq\int_0^{t-\epsilon}|t-\tau|^{-3/2}\left\|u_1^{j_1}u_2^{j_2}D_x^s(\lambda u_3)(\tau)\right\|_1d\tau\\\leq\epsilon^{-1/2}\sup_{\tau<t}\left(\sum_{I}\left\|u_1^{j_1}u_2^{j_2}D_x^s(\lambda u_3)(\tau)\right\|_1\right)\\\leq\epsilon^{-1/2}\sup_{\tau<t}\left(\sum_I\|u_1^{j_1}\|_{L^4}\|u_2^{j_2}\|_{L^4}\|D_x^s(\lambda u_3)\|_{L^2}\right).\end{gathered}$$

It remains to estimate the last factor $\|D_x^s(\lambda u_3)\|_{L^2}$. By the Kato--Ponce inequality~\cite{GO}, we have
\begin{equation}
    \|D_{x}^{s}(\lambda u_{3})\|_{2}\leq\|\lambda\|_{\infty}\|D_{x}^{s}u_{3}\|_{2}+\|D_{x}^{s}\lambda\|_{10}\|u_{3}\|_{5/2} \label{eq:D}
\end{equation}
Now let us consider $\|u_{3}\|_{5/2}$, by definition we have 
$$\|u_3\|_{5/2}
=\left(\int_{\mathbb R^3}|u_3(x)|^{5/2}\,dx\right)^{2/5}.
$$
By Hölder inequality, we have 
$$\begin{aligned}
\int |u_3|^{5/2}\,dx
&=\int (|u_3|^2)^{7/8}(|u_3|^6)^{1/8}\,dx\\
&\le \left(\int |u_3|^2\,dx\right)^{7/8}
\left(\int |u_3|^6\,dx\right)^{1/8}.
\end{aligned}$$
Since $$\int |u_3|^2\,dx=\|u_3\|_2^2,
\qquad
\int |u_3|^6\,dx=\|u_3\|_6^6.
$$
We have 
\[
\int |u_3|^{5/2}\,dx
\le
\|u_3\|_2^{\,2\cdot 7/8}\,
\|u_3\|_6^{\,6\cdot 1/8}
=
\|u_3\|_2^{7/4}\|u_3\|_6^{3/4}.
\]
and then 
\[
\begin{aligned}
\|u_3\|_{5/2}
&\le \|u_3\|_2^{\,\frac74\cdot\frac25}
      \|u_3\|_6^{\,\frac34\cdot\frac25}=\|u_3\|_2^{7/10}\|u_3\|_6^{3/10}.
\end{aligned}
\]

By the definition of $H_1$ norm, we have 
$\|u_3\|_{H^1}^2=\|u_3\|_2^2+\|\nabla u_3\|_2^2.$ So both $\|u_3\|_2$ and $\|\nabla u_3\|_2$ are smaller than $\|u_3\|_{H^1}$. By soblev inequality under three dimension, we have
$$\|u_3\|_6\le C\|\nabla u_3\|_2\le C\|u_3\|_{H^1}.$$
Now we have 
$$
\begin{aligned}
\|u_3\|_{5/2}
&\le \|u_3\|_2^{7/10}\|u_3\|_6^{3/10}\leq\|u_3\|_{H^1}^{7/10}\big(C\|u_3\|_{H^1}\big)^{3/10}\\
&=C^{3/10}\|u_3\|_{H^1}^{\,7/10+3/10}\\
&=C^{3/10}\|u_3\|_{H^1}.
\end{aligned}
$$

By Plancherel's theorem, we have 
$$
\|D_x^s u_3\|_2^2
=\int_{\mathbb R^3}(1+|\xi|^2)^s|\widehat{u_3}(\xi)|^2\,d\xi
=\|u_3\|_{H^s(\mathbb R^3)}^2.$$
Substituting these bounds into \eqref{eq:D}, we obtain
$$\|D_x^s(\lambda u_3)\|_2
\leq
\|\lambda\|_\infty\|u_3\|_{H^s}
+
\|D_x^s\lambda\|_{10}\|u_3\|_{H^1}.$$
By Bernstein's inequality and the uniform $H^1$ bound, we have 
$$
 \left(\sum_I\|u_i^{j}\|_{L^4(I)}^2\right)^{1/2}
 \leq 2^{3j/4}\|u_i^{(j)}\|_2=2^{-j/4}2^j\|u_i^{(j)}\|_2=2^{-j/4}\|u_i^{(j)}\|_{H^1}\leq 2^{-j/4}.
$$
Altogether, we obtain
$$
\eqref{eq:firstpart}\leq C\epsilon^{-1/2}2^{-(j_1+j_2)/4}
 \left(1+\sup\|u(\tau)\|_{H^s_{\mathrm loc}}\right).
$$
\par\medskip
\textbf{Estimate for \eqref{eq:secondpart}.}
By unitarity and duality,
\begin{equation}
    \int_0^\epsilon\left|\left\langle e^{-i\tau^{\prime}\Delta}\psi,\left.u_1^{j_1}u_2^{j_2}D_x^s(\lambda u_3)\right\rangle\right|d\tau^{\prime}\right.\leq\int_0^\epsilon \sum_I\left\|e^{-i\tau^{\prime}\Delta}\psi\right\|_{L^{2}}\left\|u_1^{j_1}\right\|_{L^\infty}\left\|u_2^{j_2}\right\|_{L^\infty}\left\|D_x^s(\lambda u_3)\right\|_{L^{2}}d\tau^{\prime},\label{eq: duality}
\end{equation}
where $\psi\in L^2(I)$ with $\|\psi\|_{L^2}\le1$.
For the factor $u_2^{(j_2)}$, Bernstein's inequality gives
$$\left(\|u_2^{j_2}\|_{L^\infty(I)}^2\right)^{1/2}
 \leq 2^{3j_2/2}\|u_2^{j_2}\|_2\leq 2^{j_2/2}\|u_2^{j_2}\|_{H_1}.$$
By the Cauchy--Schwarz inequality, we have 
$$\begin{aligned}
    \eqref{eq: duality} &\leq \left(1+\sup\|u(\tau)\|_{H^s_{\mathrm loc}}\right) \int_0^\epsilon \sum_I \left\|e^{-i\tau^{\prime}\Delta}\psi\right\|_{L^{2}}2^{j_2/2}\|u_2^{j_2}\|_{H^1}\left\|D_x^s(\lambda u_3)\right\|_{L^{2}}\left\|u_1^{j_1}\right\|_{L^\infty}d\tau^{\prime} \\&\leq C\left(1+\sup\|u(\tau)\|_{H^s_{\mathrm loc}}\right)2^{j_2/2}\int_0^\epsilon \left\|u_1^{j_1}\right\|_{L^\infty}d\tau^{\prime}.
\end{aligned}$$
By Hölder's inequality and Bernstein's inequality, we have
$$\int_0^\epsilon \left\|u_1^{j_1}\right\|_{L^\infty}d\tau^{\prime}\leq \epsilon^{7/10} \|u_1^{(j_1)}\|_{L_t^{10/3}L_x^\infty}
 \leq \epsilon^{7/10}2^{(9/10-1)j_1}=\epsilon^{7/10}2^{-j_1/10}.$$
In the end, we have
\begin{equation}
     \eqref{eq:secondpart}\leq \epsilon^{7/10}2^{-j_1/10}2^{j_2/2}
 \left(1+\sup_{0\le\tau\le t}\|u(\tau)\|_{H^s_{\mathrm loc}}\right).
\end{equation}

Combining \eqref{eq:firstpart} and \eqref{eq:secondpart} on each unit cube bounds their contribution by
\begin{equation}
 C\left(\epsilon^{-1/2}2^{-(j_1+j_2)/4}
       +\epsilon^{7/10}2^{-j_1/10+j_2/2}\right)
 \left(1+\sup_{0\le\tau\le t}\|u(\tau)\|_{H^s_{\mathrm loc}}\right).
\label{eq: bounedconclusion}
\end{equation}
To balance the two coefficients, we choose $\epsilon$ such that $\epsilon^{-1/2}2^{-(j_1+j_2)/4}=\epsilon^{7/10}2^{-j_1/10+j_2/2}$, that is, $\epsilon=2^{-(j_1+5j_2)/8}$. In particular, $\epsilon\le 1$. Substituting into the first coefficient yields
$$2^{(j_1+5j_2)/16-(j_1+j_2)/4}
 =2^{(-3j_1+j_2)/16},$$
We conclude that
\begin{equation}
    \eqref{eq: bounedconclusion}\ \le C\,2^{(-3j_1+j_2)/16}
 \left(1+\sup_{0\le\tau\le t}\|u(\tau)\|_{H^s_{\mathrm loc}}\right). \label{eq: firstbound}
\end{equation}
We now treat the case where $j_1$ and $j_2$ are bounded. Define $M_r(t)=1+\sup\|u(\tau)\|_{H^r_{\mathrm{loc}}},$
where the supremum is taken over $0\le\tau\le t$.
$$\left\|
\int_0^t e^{i(t-\tau)\Delta}
\big[u_1^{(j_1)}u_2^{(j_2)}D_x^s(\lambda u_3)\big](\tau)\,d\tau
\right\|_{L^2_{\mathrm{loc}}}\leq\left\|\int_0^{t-A}\cdots\right\|_\infty+\left\|\int_{t-A}^t\cdots\right\|_2$$
The first term is estimated as in \eqref{eq:firstpart}, with $\epsilon$ replaced by $A$, which give
$$\left\|\int_0^{t-A}\cdots\right\|_\infty \leq CA^{-1/2}2^{-(j_1+j_2)/4}
 \left(1+\sup\|u(\tau)\|_{H^s_{\mathrm loc}}\right).$$
For the second term, duality gives
\begin{equation}
    \begin{aligned}
\left\|\int_{t-A}^t\cdots\right\|_2&\leq\int_0^A
\left|\left\langle
D_x^{1/2}e^{-i\tau'\Delta}\psi,\,
u_1^{(j_1)}u_2^{(j_2)}D_x^{s-1/2}(\lambda u_3)
\right\rangle\right|\,d\tau'\\
&\le\sum_I\int_0^A\int_I
|D_x^{1/2}e^{-i\tau'\Delta}\psi|\,
|u_1^{(j_1)}|\,|u_2^{(j_2)}|\,
|D_x^{s-1/2}(\lambda u_3)|\,dx\,d\tau'\\
&\le\sum_I\int_0^A
\|D_x^{1/2}e^{-i\tau'\Delta}\psi\|_{L^2(I)}
\|u_1^{(j_1)}\|_{L^\infty(I)}
\|u_2^{(j_2)}\|_{L^\infty(I)}
\|D_x^{s-1/2}(\lambda u_3)\|_{L^2(I)}
\,d\tau'.
\end{aligned} \label{eq:duality2}
\end{equation}
Since $\sup\|D_x^{s-1/2}(\lambda u_3)(\tau)\|_{L^2(I)}
\leq M_{s-1/2}(t)$, we obtain
\begin{equation}
 \eqref{eq:duality2} \leq\left\{
\sum_I\int_0^A
\|D_x^{1/2}e^{-i\tau'\Delta}\psi\|_{L^2(I)}
\|u_1^{(j_1)}(t-\tau')\|_{L^\infty(I)}
\|u_2^{(j_2)}(t-\tau')\|_{L^\infty(I)}
\,d\tau'\right\}M_{s-1/2}(t). \label{eq: boundedscondpart}
\end{equation}

Note that the first line of \eqref{eq:duality2} displays only the principal term. Writing $a=u_1^{(j_1)}u_2^{(j_2)}$ and $g=D_x^{s-1/2}(\lambda u_3)$, moving $D_x^{1/2}$ onto the test function also produces the commutator $[D_x^{1/2},a]g$. In its kernel representation, the difference $a(x)-a(x-z)$ supplies a factor of $|z|$, making the kernel integrable at the origin. Since $j_1,j_2<B$, the low-frequency bounds control the square sum of the local $L^\infty$ norms of $\nabla a$. Applying Hölder’s inequality on each unit cube and summing therefore gives
$$
\|[D_x^{1/2},a]g\|_{L^2}
\le C\sup_I\|g\|_{L^2(I)}.
$$
By $L^2$ unitarity and the local product estimate for $\lambda u_3$, integration over $0\le\tau'\le A$ bounds this contribution by $CM_{s-1/2}(T)$. It is thus included in the lower-order bound.

By the local smoothing estimate~\cite{ConstantinSaut1988,KPV1991}, we have
\begin{equation}\|D_x^{1/2}(e^{i\tau^{\prime}\Delta}\psi)\|_{L^2([0,A]\times I)}\leq C\|\psi\|_2. \label{eq: localsmoothproperty}
\end{equation}
Consequently,
$$\begin{aligned}
\{\cdots\}
&\le\sum_I
\|D_x^{1/2}e^{-i\tau'\Delta}\psi\|_{L^2([0,A]\times I)}
\|u_1^{(j_1)}\|_{L^4(J;L^\infty(I))}
\|u_2^{(j_2)}\|_{L^4(J;L^\infty(I))}.
\end{aligned}$$
Following Bourgain~\cite{B}, one could estimate these factors using the space-time Fourier restriction norms of~\cite{bourgain1993}; here we instead use a smooth time cutoff. Applying the local smoothing estimate \eqref{eq: localsmoothproperty} and the Cauchy--Schwarz inequality, we obtain
\begin{equation}
    \{\cdots\}
\le C
\left(\sum_I
\|u_1^{(j_1)}\|_{L^4(J;L^\infty(I))}^2\right)^{1/2}
\left(\sum_I
\|u_2^{(j_2)}\|_{L^4(J;L^\infty(I))}^2\right)^{1/2}.
 \label{eq: bracket}
\end{equation}
Let \(J=[t-A,t]\), and choose a smooth time cutoff \(\chi\) supported in \([t-A-1,t+1]\) such that \(\chi\equiv1\) on \(J\). Since \(\chi\) depends only on time, \(\chi u_i^{(j_i)}\) remains spatially localized at frequency \(2^{j_i}\). Applying the localized Bernstein inequality on each unit cube, followed by the one-dimensional Sobolev embedding $H_t^{1/4}\hookrightarrow L_t^4$
~\cite[Theorem~6.5]{DiNezzaPalatucciValdinoci2012},and then summing in \(\ell^2\) over the cubes, we obtain 
\begin{equation}
    \left(\sum_I\|u_i^{(j_i)}\|_{L^4(J;L^\infty(I))}^2\right)^{1/2}
\leq
2^{3j_i/2}\|\chi u_i^{(j_i)}\|_{H_t^{1/4}L_x^2}. \label{eq: cutoff}
\end{equation}

We have $\|u_i^{(j_i)}(\tau)\|_2\leq 2^{-j_i}$ and $\|\chi u_i^{(j_i)}\|_{L_{t,x}^2}\leq C2^{-j_i}.$ Applying triangle inequality to the function $i\partial_tu+\Delta u+\lambda|u|^2u=0$, we have $$
\|\partial_tu\|_{H_x^{-1}}
\le \|\Delta u\|_{H_x^{-1}}
+\|\lambda|u|^2u\|_{H_x^{-1}}.$$
For the terms on the right-hand side, we have
$$
\|\Delta u\|_{H_x^{-1}}^2=\int_{\mathbb R^3}
\frac{|\xi|^4}{1+|\xi|^2}|\widehat u(\xi)|^2\,d\xi\le\int_{\mathbb R^3}(1+|\xi|^2)|\widehat u(\xi)|^2\,d\xi
=\|u\|_{H_x^1}^2.$$
$$
\|\lambda|u|^2u\|_{H_x^{-1}}
\le \|\lambda|u|^2u\|_2\le \|\lambda\|_\infty
\left(\int_{\mathbb R^3}|u|^6\,dx\right)^{1/2}=\|\lambda\|_\infty\|u\|_6^3
\leq \|\lambda\|_\infty\|u\|_{H_x^1}^3.$$

Hence $\sup_\tau\|\partial_tu(\tau)\|_{H^{-1}_x}\le C$, and consequently
$$2^{-j_i}\|\partial_tu_i^{(j_i)}(\tau)\|_2
\le C\|\partial_tu_i(\tau)\|_{H_x^{-1}}
\le C.$$
\begin{equation}
    \|\partial_tu_i^{(j_i)}\|_2\leq 2^{j_i}.\label{eq: partial_tu_i}
\end{equation}
Moreover $$\|\chi u_i^{(j_i)}\|_{H_t^1L_x^2}^{\,2}
=
\|\chi u_i^{(j_i)}\|_{L_{t,x}^2}^{\,2}
+
\|\partial_t(\chi u_i^{(j_i)})\|_{L_{t,x}^2}^{\,2}.$$
where $$\partial_t(\chi u_i^{(j_i)})=\chi'u_i^{(j_i)}+\chi\partial_tu_i^{(j_i)}$$
By applying \eqref{eq: partial_tu_i}, we have
$$\|\chi u_i^{(j_i)}\|_{H_t^1L_x^2}\leq C2^{j_i}.$$
Interpolating between the \(L_{t,x}^2\) and \(H_t^1L_x^2\) estimates with interpolation parameter \(\theta=\tfrac14\), we obtain
$$\begin{aligned}
\|\chi u_i^{(j_i)}\|_{H_t^{1/4}L_x^2}
&\le
\|\chi u_i^{(j_i)}\|_{L_{t,x}^2}^{3/4}
\|\chi u_i^{(j_i)}\|_{H_t^1L_x^2}^{1/4}\\
&\leq C(2^{-j_i})^{3/4}(2^{j_i})^{1/4}
=C2^{-j_i/2}.
\end{aligned}$$
Plug back to \eqref{eq: cutoff}, we have 
$$\left(\sum_I\|u_i^{(j_i)}\|_{L^4(J;L^\infty(I))}^2\right)^{1/2}
\leq C\,2^{3j_i/2}2^{-j_i/2}
=C2^{j_i}.$$
Plug back to \eqref{eq: bracket}, we have 
$$\{\cdots\}\le C2^{j_1+j_2}.$$
Therefore,
\begin{equation}
    \eqref{eq: boundedscondpart} \leq C2^{j_1+j_2}M_{s-1/2}(t).
\end{equation}

Combining the above estimates, we obtain the second bound
\begin{equation}
   \begin{aligned}\left\|\int_0^t e^{i(t-\tau)\Delta}
\big[u_1^{(j_1)}u_2^{(j_2)}D_x^s(\lambda u_3)\big](\tau)\,d\tau
\right\|_{L^2_{\mathrm{loc}}}&\leq\left\|\int_0^{t-A}\cdots\right\|_\infty+\left\|\int_{t-A}^t\cdots\right\|_2\\& \leq 
CA^{-1/2}2^{-(j_1+j_2)/4}M_s(t)
+
C2^{j_1+j_2}M_{s-1/2}(t).
\end{aligned}  \label{eq: secondbound}
\end{equation}
Summation over $j_1,j_2\in\mathbb{Z}_+$ is split into $j_1+j_2<B$ and $j_1+j_2 \ge B$, to which we apply \eqref{eq: secondbound} and \eqref{eq: firstbound}, respectively. For $j_1+j_2<B$, we have
$$\begin{aligned}
\sum_{\substack{0\le j_2\le j_1\\j_1+j_2<B}}
2^{-(j_1+j_2)/4}
&\le
\sum_{j_1=0}^{\infty}\sum_{j_2=0}^{\infty}
2^{-j_1/4}2^{-j_2/4}\\
&=\left(\sum_{j=0}^{\infty}2^{-j/4}\right)^2
\le C.
\end{aligned}$$
$$
\begin{aligned}
\sum_{\substack{0\le j_2\le j_1\\j_1+j_2<B}}2^{j_1+j_2}
&\le \sum_{n=0}^{B-1}(n+1)2^n\\
&\le B\sum_{n=0}^{B-1}2^n\\
&=B(2^B-1)\le B2^B.
\end{aligned}$$
For $j_1+j_2\ge B$, since $j_2\le j_1$, we have $2^{(-3j_1+j_2)/16}\le 2^{-(j_1+j_2)/16}.$ Setting $n=j_1+j_2$
$$\begin{aligned}
\sum_{\substack{0\le j_2\le j_1\\j_1+j_2\ge B}}
2^{-(j_1+j_2)/16}
&\le\sum_{n=B}^{\infty}(n+1)2^{-n/16}\\
&=\sum_{n=B}^{\infty}
(n+1)2^{-n/272}\,2^{-n/17}\\
&\le C\sum_{n=B}^{\infty}2^{-n/17}
\le C2^{-B/17}.
\end{aligned}$$

Collecting these bounds, we arrive at
\begin{equation}
    \begin{aligned}
\|u(t)-e^{it\Delta}\varphi\|_{H^s_{\mathrm{loc}}}
&\le CA^{-1/2}M_s(t)
+C B2^B M_{s-1/2}(t)
+C2^{-B/17}M_s(t).
\end{aligned} \label{eq: finalestimate}
\end{equation}
Taking the constants $A, B$ in \eqref{eq: finalestimate} sufficiently large implies that
$$\|u(t)-e^{it\Delta}\varphi\|_{H^s_{\mathrm{loc}}}\leq\frac{1}{10}\left(\sup_{\tau<t}\|u(\tau)\|_{H_{\mathrm{loc}}^s}\right)+C\left(\sup_{\tau<t}\|u(\tau)\|_{H_{\mathrm{loc}}^{s-\frac{1}{2}}}\right).$$
\begin{equation}\sup_{0\le t\le T}\|u(t)\|_{H^s_{\mathrm{loc}}}
\le \|\varphi\|_{H^s}
+C\sup_{0\le t\le T}\|u(t)\|_{H^{s-1/2}_{\mathrm{loc}}}. \label{eq:final}
\end{equation}
If $1<s\le \tfrac32$, then $s-\tfrac12\le 1$, and the lower-order term in \eqref{eq:final} is controlled by the uniform $H^1$ bound. Suppose now that \(s>\tfrac32\). Set $\theta=(s-\tfrac32)/(s-1)$, so that $s-\tfrac12=(1-\theta)+\theta s$. Interpolating between $H^1$ and $H^s$ for smooth localizations to unit cubes and applying Young's inequality
$$
C\sup_{0\le t\le T}\|u(t)\|_{H^{s-1/2}_{\mathrm loc}}
\le \tfrac12\sup_{0\le t\le T}\|u(t)\|_{H^s_{\mathrm loc}}+C_s.$$
Inserting this bound into \eqref{eq:final} and absorbing the first term, we conclude that
$$
\sup_{0\le t\le T}\|u(t)\|_{H^s_{\mathrm{loc}}}
\le 2\|\varphi\|_{H^s}+C_s.
$$

This proves the proposition. 
\hfill\(\square\)

\textbf{Proposition 2.}
Let $s>1$ and $3\le n<\infty$. Suppose that $\lambda=\lambda(x)$
is real-valued and time-independent, with
\[
    \lambda\in L^n(\mathbb R^3),
    \qquad D_x^s\lambda\in L^n(\mathbb R^3).
\]
Let $u$ be a global energy-space solution of
\[
    i\partial_t u+\Delta u+\lambda(x)|u|^2u=0,
    \qquad u(0)=\varphi\in H^s(\mathbb R^3).
\]
If $\sup_{t\in\mathbb R}\|u(t)\|_{H^1}<\infty$, then
\[
    \sup_{t\in\mathbb R}\|u(t)\|_{H^s_{\mathrm{loc}}}<\infty.
\]

\textbf{Proof.}
We adapt the proof of Proposition~1. Since $s>1\ge 3/n$,
Sobolev embedding gives $\lambda\in L^\infty$, and
$\nabla\lambda\in L^n$. In the fractional Leibniz estimate
\eqref{eq:D}, replace $5/2$ by $2n/(n-2)$. Indeed,
\[
    \frac1n+\frac{n-2}{2n}=\frac12,
    \qquad 2\le \frac{2n}{n-2}\le 6,
\]
so the uniform $H^1$ bound controls the solution factor.
The same estimate applies at order $s-\tfrac12$, since
$D_x^{s-1/2}\lambda=D_x^{-1/2}D_x^s\lambda\in L^n$.
The product rule with the same exponents shows that multiplication
by $\lambda$ is bounded on $H^1$ and, by duality, on $H^{-1}$.

The unit-interval Strichartz estimate for $u$ used in
Proposition~1 applies with the same exponents. When one
derivative falls on the coefficient, we use H\"older's
inequality with $1/n+3/p=5/6$. Since $2\le p\le6$, the
uniform $H^1$ bound controls all three solution factors.
Spatial Sobolev embedding then gives
\[
    \|u\|_{L_t^{10/3}(J;L_x^\infty)}\le C
\]
uniformly over unit time intervals $J$. Since $\lambda$ is
bounded and the dyadic projections are uniformly bounded on
$L^\infty$, the same estimate holds for $u_1^{(j_1)}$
for each choice of input in the $j_1$-position.
Using this bound for $u_1^{(j_1)}$ and taking
$\epsilon=2^{-(j_1+5j_2)/8}$ as in Proposition~1, we obtain
the near-time coefficient
\[
    \epsilon^{7/10}2^{j_2/2}
    =2^{(-7j_1+5j_2)/80}
    \le 2^{-j_1/40},
    \qquad 0\le j_2\le j_1.
\]
The far-time coefficient satisfies
\[
    \epsilon^{-1/2}2^{-(j_1+j_2)/4}
    =2^{(-3j_1+j_2)/16}
    \le 2^{-j_1/8}.
\]
Thus the contribution from $j_1+j_2\ge B$ is bounded by
\[
    C M_s(t)\sum_{j_1\ge B/2}(j_1+1)2^{-j_1/40}.
\]
The sum tends to zero as $B\to\infty$. For bounded indices,
the product estimate at order $s-\tfrac12$ and the $H^{-1}$
multiplier bound above allow us to apply the local smoothing
and time-cutoff estimates of Proposition~1. The same absorption
and interpolation give the asserted bound for $t\ge0$.
Applying this argument to $\overline{u(-t)}$ gives the bound
for $t\le0$.
\hfill\(\square\)

\bibliographystyle{amsplain}
\bibliography{references}

\end{document}